\documentclass[11pt,reqno]{amsart}
\usepackage[T1]{fontenc}
\usepackage{lmodern,microtype,mathtools,amssymb,needspace}
\usepackage[a4paper,textwidth=152mm,textheight=236mm,centering]{geometry}
\usepackage[hidelinks,bookmarksnumbered,pdfusetitle]{hyperref}
\hypersetup{pdfauthor={Jinjun Li}}
\newtheorem{theorem}{Theorem}[section]
\newtheorem{proposition}[theorem]{Proposition}
\newtheorem{lemma}[theorem]{Lemma}
\newtheorem{corollary}[theorem]{Corollary}
\theoremstyle{remark}
\newtheorem*{remark}{Remark}
\newtheorem{numberedremark}[theorem]{Remark}
\theoremstyle{plain}
\numberwithin{equation}{section}
\newcommand{\R}{\mathbb R}
\newcommand{\Z}{\mathbb Z}
\newcommand{\T}{\mathbb T}
\newcommand{\E}{\mathbb E}
\newcommand{\e}{\mathrm e}
\newcommand{\rd}{\,\mathrm d}
\newcommand{\ind}{\mathbf 1}
\newcommand{\norm}[1]{\lVert#1\rVert}

\title{A Fourier restriction criterion for Riesz products}

\author[J.~Li]{Jinjun Li}

\address[J. J. Li]{School of Mathematics and Information Science, Guangzhou University, Guangzhou 510006, P. R. China}
\email{lijinjun@gzhu.edu.cn}
\date{}

\subjclass[2020]{Primary 42B10; Secondary 42A55}

\keywords{Fourier restriction; Riesz product; multilinear extension; convolution powers}

\begin{document}
\begin{abstract}
On $\T=\R/\Z$ consider the Riesz product
\[
 \mu=\prod_{j=1}^{\infty}\bigl(1+a_j\cos(2\pi\lambda_jx)\bigr)\,dx,
\]
where $dx$ is normalized Lebesgue measure, $a=(a_j)_{j\ge1}$ with
$a_j\in[-1,1]$, and the product denotes the weak limit of its finite products.
For positive integer frequencies satisfying $\lambda_j>\sum_{i<j}\lambda_i\quad (j\ge 2)$
and $2<s<\infty$, boundedness of $g\mapsto\widehat{g\mu}$ from $L^2(\mu)$ to $L^s(\R)$,
$\widehat\mu\in L^s(\mathbb R)$, and $a\in\ell^s$ are equivalent.
Even with infinitely many signed representations of an integer, the logarithms
of the scalar and operator norms on the lattice are comparable to $\sum_j|a_j|^s$.
At $s=2$, $\widehat\mu\in L^2(\R)$
holds exactly when $a\in\ell^2$, and $L^2(\mu)\to L^2(\R)$ extension
holds exactly when $a\in\ell^1$. For $1<s<\infty$, the equivalence
$\widehat\mu\in L^s(\R)\Longleftrightarrow a\in\ell^s$ holds whenever
zero has only the trivial signed representation.
For $m$ products with common frequencies satisfying $\lambda_j>2\sum_{k<j}\lambda_k$
and respective amplitudes $(a_{i,j})_j$, the multilinear extension estimate
at $2<s<\infty$ holds exactly when $(\prod_{i=1}^m a_{i,j})_j\in\ell^s$.
The same range holds after each measure is restricted to any Borel set of positive mass.
\end{abstract}
\maketitle
\pagestyle{headings}
\thispagestyle{plain}
\raggedbottom

\section{Introduction and main theorem}

For a finite positive Borel measure \(\nu\) on \(\R^d\), restriction at \(1\le p\le2\) means that
\[
 \|\widehat f\|_{L^2(\nu)}\le C_{\nu,p}\|f\|_{L^p(\R^d)}
 \qquad(f\in\mathcal S(\R^d)).
\]
Let $s$ be the conjugate exponent of $p$, with $s=\infty$ when $p=1$.
For $1<p\le2$, the Hausdorff--Young inequality controls the $L^s(\R^d)$
norm of $\widehat f$, but this bound alone gives no control on a
Lebesgue-null set. When $\nu$ is singular, the restriction estimate
defines a bounded trace from $L^p(\R^d)$ to $L^2(\nu)$ by density of
the Schwartz class. By duality, the restriction estimate is equivalent to the extension estimate
\[
\|\widehat{g\nu}\|_{L^s(\R^d)}
\le C_{\nu,p}\|g\|_{L^2(\nu)}
\qquad(g\in L^2(\nu)).
\]  
A basic question is which properties of $\nu$
determine the range of admissible exponents $s$. For a class of Riesz products, we give a complete characterization of this
range in terms of the amplitudes.

Riesz products are a classical tool for constructing singular measures
whose Fourier coefficients admit explicit formulas under suitable
frequency separation \cite{Riesz,Peyriere}.
They have been used to study Hausdorff dimension and Fourier spectra
\cite{Peyriere,Fraser}, as well as $L^p$-improving properties of
convolution operators \cite{Ritter,DHR}.

On $\T=\R/\Z$ with normalized Lebesgue measure $dx$, let
$a=(a_j)_{j\ge1}$ with $a_j\in[-1,1]$. Consider the finite Riesz products
\begin{equation}\label{eq:product}
 d\mu_N(x)=\prod_{j=1}^{N}\bigl(1+a_j\cos(2\pi\lambda_jx)\bigr)\,dx
          :=P_N(x)\,dx .
\end{equation}
Write $S_0=0$, $S_j=\sum_{i=1}^j\lambda_i$. Unless otherwise stated,
the positive integers $\lambda_j$ satisfy
\begin{equation}\label{eq:super}
 \lambda_j>S_{j-1}\qquad(j\ge2).
\end{equation}
This is strictly weaker than the classical condition
$\lambda_{j+1}\ge3\lambda_j$ \cite[Chapter 13]{Mattila}, as
$\lambda_j=2^{j-1}$ shows.  Lemma~\ref{lem:weak-limit} gives weak
convergence of $\mu_N$ on $\T$ to a probability measure $\mu$.
For $g\in L^1(\mu;\mathbb C)$, write
$\widehat{g\mu}(\xi)=\int_{[0,1)}g(x)\e^{-2\pi i\xi x}\rd\mu(x)$, $\xi\in\R$.
Testing on $g=1$ gives the necessary condition $\widehat\mu\in L^s(\R)$.
For these products the amplitudes determine when this test suffices.

\begin{theorem}\label{thm:main}
For $\mu$ as in \eqref{eq:product}--\eqref{eq:super} and $2<s<\infty$, the following are equivalent.
\begin{align}
 &\norm{\widehat{g\mu}}_{L^s(\R)}
       \le C_{\mu,s}\norm g_{L^2(\mu)}
       \quad\text{for all }g\in L^2(\mu),\label{eq:extension}\\
 &\widehat\mu\in L^s(\R),\label{eq:scalar}\\
 &\sum_{j\ge1}|a_j|^s<\infty.\label{eq:sum}
\end{align}
\end{theorem}

We call the equivalence of \eqref{eq:scalar} and \eqref{eq:sum}
the \emph{scalar criterion}. For a dense set of $\alpha\in(0,1)$ and
each $2/\alpha<s<4/\alpha-2$, Hambrook and {\L}aba
\cite[Theorem~2]{HambrookLaba} construct a Salem measure $\nu$ on the
line whose Fourier decay gives $\widehat\nu\in L^s(\R)$, yet the
$L^2(\nu)\to L^s(\R)$ extension estimate fails.
For the Riesz products in Theorem~\ref{thm:main}, the main step is to
control the Gram matrix of the finite products when several signed words
contribute to the same Fourier coefficient.

\medskip\noindent\textbf{Frequency hypotheses and signed representations.}\enspace
A \emph{signed word} is a finitely supported sequence $\varepsilon$
with entries in $\{-1,0,1\}$. It gives a \emph{signed representation}
of $k\in\Z$ if its value $v(\varepsilon)=\sum_j\varepsilon_j\lambda_j$
equals $k$. We denote the zero word by $0$.

For every $1<s<\infty$, the scalar equivalence
$\widehat\mu\in L^s(\R)\Longleftrightarrow a\in\ell^s$ holds under
the sole frequency assumption that $v(\varepsilon)=0$ implies
$\varepsilon=0$ (Proposition~\ref{prop:scalar-nozero}).  We call this condition \emph{uniqueness at zero}.
The operator estimate in Theorem~\ref{thm:main} uses \eqref{eq:super}.
Under the stronger separation condition \eqref{eq:sep}, each integer
has at most one signed representation, which yields the exact convolution
identity in Section~\ref{sec:applications}.

\begin{numberedremark}\label{rem:zero-word}
The classical condition $\lambda_{j+1}\ge3\lambda_j$ implies
\begin{equation}\label{eq:sep}
 \lambda_j>2S_{j-1}\qquad(j\ge2).
\end{equation}
\begin{enumerate}
\renewcommand{\theenumi}{\roman{enumi}}
\renewcommand{\labelenumi}{\textup{(\theenumi)}}
\item\label{rem:zero-word-zero} Under \eqref{eq:super}, only the zero word represents zero.
For a nonzero word $\varepsilon$, let $j$ be its last nonzero index.
Since $|\varepsilon_i|\le1$,
\[
 |v(\varepsilon)|\ge\lambda_j-S_{j-1}>0.
\]
The integer $1$ can nevertheless have infinitely many signed representations.
For example, set $\lambda_1=1$ and, for $k\ge1$, let
\[
 \lambda_{2k}=(S_{2k-1}+1)^2,\qquad \lambda_{2k+1}=S_{2k}+1.
\]
These frequencies satisfy \eqref{eq:super}, and
$1=\lambda_{2k+1}-\sum_{i=1}^{2k}\lambda_i$ for every $k\ge1$.
\item\label{rem:zero-word-unique} Under \eqref{eq:sep}, every integer has at most one signed
representation. For two distinct words $\varepsilon$ and $\eta$, let
$j$ be the largest index where $\varepsilon_j\ne\eta_j$.
The $j$th digits differ by at least one and all earlier digits by at most
two in absolute value. Thus
\[
 |v(\varepsilon)-v(\eta)|\ge\lambda_j-2S_{j-1}>0.
\]
\end{enumerate}
Both arguments include $j=1$, since $S_0=0$ and $\lambda_1>0$.
\end{numberedremark}

Uniqueness at zero is strictly weaker than \eqref{eq:super}. For the
successive triples $10^k(2,3,4)$, $k\ge0$, the last occupied triple
in a nonzero word contributes at least $10^k$ in absolute value,
whereas all earlier frequencies sum to $10^k-1$. Thus uniqueness at
zero holds, although $4<2+3$ violates \eqref{eq:super} in the first triple.

The ratio bound $\lambda_{j+1}\ge2\lambda_j$ implies \eqref{eq:super}.
For every $1<q<2$, Proposition~\ref{prop:resonance} gives an example
with $\lambda_{j+1}\ge q\lambda_j$ and $a\in\ell^s$ for some $s=s(q)>2$.
The normalized products converge weakly to $\delta_0$, whose Fourier
transform is identically one, so \eqref{eq:sum} fails to imply \eqref{eq:scalar}.

\begin{numberedremark}\label{rem:classical-dichotomy}
The classical $\ell^2$ dichotomy is due to Zygmund
\cite[pp.~438--440]{Zygmund} for $\lambda_{j+1}/\lambda_j>q>3$ with $q$
fixed. Mattila \cite[Theorem~13.2]{Mattila} treats $\lambda_{j+1}\ge3\lambda_j$,
and Peyri\`ere \cite[Section~4.1]{Peyriere} treats dyadic frequencies.
Proposition~\ref{prop:end} assumes only uniqueness at zero. If $a\in\ell^2$,
then $\mu=w\,dx$ is equivalent to $dx$ and $P_N\to w$ in every finite
$L^r(\T)$, $r\ge1$. Otherwise $\mu$ is singular. For example, under
\eqref{eq:super} the amplitudes $a_j=j^{-1/2}$ give a singular measure
with extension for every $2<s<\infty$ by Theorem~\ref{thm:main}.
\end{numberedremark}
At $s=2$, Proposition~\ref{prop:end} gives the scalar criterion
$a\in\ell^2$ and the extension criterion $a\in\ell^1$, the latter
being equivalent to boundedness of the density. At $s=\infty$, every
probability measure satisfies $\|\widehat{g\mu}\|_\infty\le\|g\|_{L^2(\mu)}$.

\medskip\noindent\textbf{Relation to earlier results.}\enspace
Classical restriction theory connects the sphere estimate \cite{Tomas,Mattila}
with Kakeya estimates \cite{Tao} and has applications to distance sets
\cite{Erdogan,DGOWWZ} and Schr\"odinger estimates \cite{Strichartz,DuZhang}.
For fractal measures, mass bounds and Fourier decay give restriction estimates
\cite{Mockenhaupt,Mitsis,BakSeeger}, with quantitative dependence on
these bounds studied in \cite[Appendix~B]{HLP}. Carnovale, Fraser and
de Orellana use the Fourier spectrum together with Frostman bounds
\cite[Theorems~3.1--3.2]{CFORestriction} or $L^q$-dimensions
\cite[Theorems~3.1--3.2]{CFOLq}. The criterion in Theorem~\ref{thm:main}
depends only on the amplitudes once \eqref{eq:super} holds.

An exact moment criterion also holds for independent Moran digits under a
uniform one-level frame bound \cite[Theorem~2.5]{Li}. For a Riesz product,
the first digit can depend on the tail. For example, take
$\lambda_j=2^{j-1}$, $a_1\ne0$, and $a_j=0$ for $j\ge2$. Write
$x=(d+y)/2$ with $d\in\{0,1\}$ and $y\in[0,1)$. Under $\mu$ the tail
$y$ is uniform, and the conditional probability of $d=0$ given $y$ is
$(1+a_1\cos(\pi y))/2$.

\medskip\noindent\textbf{Notation.}\enspace
We use $k\in\Z$ for integer Fourier frequencies and $\xi\in\R$ for real frequencies.
The underlying measures in the restriction and extension estimates are
finite positive Borel measures. For \(g\in L^1(\nu)\) we write \(g\nu\)
for the weighted measure \((g\nu)(B)=\int_B g\,\rd\nu\), which may be complex.
At integer frequencies the transform of a measure on $\T$ agrees with
its Fourier coefficients.
We write $*$, $*_{\T}$, and $*_{\Z}$ for convolution on $\R$, $\T$,
and $\Z$, respectively. We write $\nu\in L^r$ when $\nu$ has a density
in $L^r$ for the relevant Lebesgue measure, and $\nu|_B$ for its
restriction to a Borel set $B$. The symbol $|B|$ denotes Lebesgue measure.
We write $X\asymp Y$ if $cY\le X\le CY$ for positive constants $c,C$
independent of the varying parameter.
All logarithms are natural.

\medskip\noindent\textbf{Organization of the paper.}\enspace
Subsections~\ref{sec:sampling} and~\ref{sec:dyadic} give the scalar
and operator bounds and prove Theorem~\ref{thm:main}.
Subsection~\ref{sec:quadratic} treats the quadratic endpoint, and
Subsection~\ref{sec:resonance} gives the ratio counterexamples.
Section~\ref{sec:applications} applies the criterion to local multilinear
extension, convolution powers and sumsets.

\section{The restriction criterion and its frequency hypothesis}\label{sec:proof}
For a compactly supported finite positive measure $\nu$ on $\R$
and $2\le s<\infty$, define the optimal real-line and lattice norms by
\begin{equation*}
 \mathcal C_s(\nu)
 =\sup_{\norm g_{L^2(\nu)}\le1}
       \norm{\widehat{g\nu}}_{L^s(\R)},\qquad
 \mathcal D_s(\nu)
 =\sup_{\norm g_{L^2(\nu)}\le1}
       \left(\sum_{k\in\Z}|\widehat{g\nu}(k)|^s\right)^{1/s}.
\end{equation*}

Here \emph{lattice} means that the Fourier transform is evaluated
at integer frequencies. We also write
\[
 L_s(\nu)=\left(\sum_{k\in\Z}|\widehat\nu(k)|^s\right)^{1/s}
\]
for the scalar lattice norm. These quantities may be infinite.
We write $s'=s/(s-1)$ for the conjugate exponent. For normalized
Lebesgue measure on $\T$, Parseval and $\|c\|_{\ell^s}\le\|c\|_{\ell^2}$ for $s\ge2$
give $\mathcal D_s(dx)\le1$, with equality for $g=1$.

\subsection{Fourier coefficients and sampling}\label{sec:sampling}

The following lemma is a special case of G.~Ritter's theorem
\cite[Theorem~3.3]{GRitter}; we include a direct proof.
\begin{lemma}\label{lem:weak-limit}
Let $\lambda_j$ be positive integers and $a_j\in[-1,1]$. Suppose that
$v(\varepsilon)=0$ implies $\varepsilon=0$. Then the measures
$\mu_N$ defined by \eqref{eq:product} are probability measures and
converge weakly on $\T$ to a probability measure $\mu$. Moreover, for
every $k\in\Z$,
\[
 \widehat\mu(k)=
 \sum_{\varepsilon:\,v(\varepsilon)=k}
       \prod_{\varepsilon_i\ne0}\frac{a_i}{2},
\]
where the series is absolutely convergent. In particular,
Remark~\ref{rem:zero-word}\textup{(\ref*{rem:zero-word-zero})}
shows that these conclusions hold under
\eqref{eq:super}.
\end{lemma}

\begin{proof}
Expanding the factors in \eqref{eq:product} gives
\[
 \widehat{\mu_N}(k)=
 \sum_{\substack{\varepsilon\in\{-1,0,1\}^{N}\\v(\varepsilon)=k}}
       \prod_{\varepsilon_i\ne0}\frac{a_i}{2}.
\]
These integer Fourier coefficients are real and even.
We identify a finite word with its extension by zeros. By hypothesis,
only the zero word contributes at $k=0$, with weight one. Since each
factor is nonnegative, $\mu_N$ is a probability measure.
Replacing $a_i$ by $|a_i|$ gives another sequence of probability
measures. For each fixed $k$, their Fourier coefficients are
nonnegative, nondecreasing in $N$, and bounded by one. Hence the
series of word weights for the original amplitudes converges
absolutely at $k$, and $\widehat{\mu_N}(k)$ converges to its sum.
The uniform density of trigonometric polynomials in $C(\T)$ then
gives weak convergence to a probability measure $\mu$ and the stated
coefficient formula.
\end{proof}

Under \eqref{eq:sep},
Remark~\ref{rem:zero-word}\textup{(\ref*{rem:zero-word-unique})}
gives at most one signed representation for each integer. If a word $\varepsilon$
represents $k$, Lemma~\ref*{lem:weak-limit} therefore gives
$\widehat\mu(k)=\prod_{\varepsilon_j\ne0}(a_j/2)$. At integers with no signed
representation the coefficient vanishes (cf.~\cite[Section~3.1, (3.3)]{Fraser}). Summing over the
signed words gives
\begin{equation}\label{eq:moment}
 \sum_{k\in\Z}|\widehat\mu(k)|^s
    =\prod_{j\ge1}(1+2^{1-s}|a_j|^s)
    \qquad(0<s<\infty,\ \text{under \eqref{eq:sep}}).
\end{equation}
The product formula also holds at every finite stage under the same
hypothesis. In particular, the classical scalar lattice criterion is
\[
 \sum_{k\in\Z}|\widehat\mu(k)|^s<\infty
 \quad\Longleftrightarrow\quad
 \sum_j|a_j|^s<\infty
 \qquad(0<s<\infty).
\]

To deduce $a\in\ell^s$ from $\widehat\mu\in L^s(\R)$ in
Theorem~\ref{thm:main}, we first pass to integer frequencies using
Lemma~\ref{lem:sampling-modulation}. The two-frequency estimate
\eqref{eq:deletion} in Lemma~\ref{lem:two-frequency} then bounds
$|a_j|$ in terms of $|\widehat\mu(\lambda_j)|$ and
$|\widehat\mu(2\lambda_j)|$, even when distinct signed words
represent the same nonzero integer.
\begin{lemma}\label{lem:sampling-modulation}
Let $\nu$ be a finite positive measure supported on a fixed compact
interval $I\subset\R$. For $1\le s<\infty$, if $g\in L^1(\nu)$ and
$\widehat{g\nu}\in L^s(\R)$, then
\begin{equation}\label{eq:sample}
 \sum_{k\in\Z}|\widehat{g\nu}(k)|^s
 \le C_{s,I}\norm{\widehat{g\nu}}_{L^s(\R)}^s .
\end{equation}
For $2\le s<\infty$ and $g\in L^2(\nu)$ with
$\norm g_{L^2(\nu)}\le1$, put $g_u(x)=\e^{-2\pi iux}g(x)$. Then
\begin{equation}\label{eq:mod}
 \int_{\R}|\widehat{g\nu}(\xi)|^s\rd\xi
 =\int_0^1\sum_{k\in\Z}|\widehat{g_u\nu}(k)|^s\rd u
 \le\mathcal D_s(\nu)^s .
\end{equation}
In particular, $\mathcal C_s(\nu)\le\mathcal D_s(\nu)$.
\end{lemma}

\begin{proof}
	Choose $\chi\in C_c^\infty(\R)$ such that $\chi=1$ on $I$,
	and put $F=\widehat{g\nu}$. Since $\chi=1$ on $\operatorname{supp}\nu$, we have
	$\chi g=g$ $\nu$-almost everywhere. By Fourier
	inversion and Fubini's theorem,
	$
	F=\widehat{g\nu}
	=\widehat{(\chi g)\nu}
	=\widehat\chi*F.
	$
	By H\"older's inequality for $s>1$ and the triangle inequality for $s=1$,
	we have
	\[
	|F(k)|^s
	\le \|\widehat\chi\|_{L^1}^{s-1}
	\int_{\R}|\widehat\chi(k-\xi)|\,|F(\xi)|^s\,\rd\xi.
	\]
	Summing over $k\in\Z$ and using Tonelli's theorem, we obtain
	\[
	\sum_{k\in\Z}|F(k)|^s
	\le \|\widehat\chi\|_{L^1}^{s-1}
	\int_{\R}|F(\xi)|^s
	\sum_{k\in\Z}|\widehat\chi(k-\xi)|\,\rd\xi.
	\]
	Since $\widehat\chi$ is rapidly decreasing,
	$
	\sup_{\xi\in\R}
	\sum_{k\in\Z}|\widehat\chi(k-\xi)|<\infty,
	$
	which proves \eqref{eq:sample}.
	
	For \eqref{eq:mod}, observe that
	\[
	\widehat{g_u\nu}(k)=\widehat{g\nu}(k+u),
	\qquad
	\|g_u\|_{L^2(\nu)}=\|g\|_{L^2(\nu)}\le1.
	\]
	Hence, by decomposing $\R$ into unit intervals,
	\[
	\int_{\R}|\widehat{g\nu}(\xi)|^s\,\rd\xi
	=\int_0^1\sum_{k\in\Z}
	|\widehat{g_u\nu}(k)|^s\,\rd u
	\le \mathcal D_s(\nu)^s.
	\]
	Taking the supremum over all admissible $g$ gives
	$\mathcal C_s(\nu)\le\mathcal D_s(\nu)$.
\end{proof}

For the Riesz products, the next estimate controls each amplitude using two
Fourier coefficients, even when distinct signed words have the same value.

\begin{lemma}\label{lem:two-frequency}
Let $\lambda_j$ be positive integers and $a_j\in[-1,1]$.
Suppose that only the zero word represents zero,
and let $\mu$ be the weak limit from Lemma~\ref{lem:weak-limit}.
For every $j\ge1$,
\begin{equation}\label{eq:deletion}
 |a_j|\le 4|\widehat\mu(\lambda_j)|+|\widehat\mu(2\lambda_j)|.
\end{equation}
The same estimate holds with $\mu_N$ in place of $\mu$ for $j\le N$.
Consequently, for $1\le s<\infty$,
\[
 \|a\|_{\ell^s}\le5\|(\widehat\mu(k))_{k\ge1}\|_{\ell^s},
\]
with the analogous finite-product bound for $(a_j)_{j\le N}$.
\end{lemma}

\begin{proof}
Fix $j$. Let $\mu^{(j)}$ be the weak limit of the Riesz products
with the $j$th factor omitted. By Lemma~\ref{lem:weak-limit},
$\mu^{(j)}$ is a probability measure and, with
$u_j(x)=\cos(2\pi\lambda_jx)$,
\[
 \rd\mu=(1+a_ju_j)\,\rd\mu^{(j)}.
\]
Uniqueness at zero implies
$
 \int u_j\,\rd\mu^{(j)}=0:
$
indeed, a signed representation of $\lambda_j$ or $-\lambda_j$ using
only the other frequencies would yield a nonzero signed word of
value zero after including the $j$th frequency.

Both measures are even, so their integer Fourier coefficients
are the corresponding cosine integrals. Consequently,
\[
\begin{aligned}
 |\widehat\mu(\lambda_j)|
 =\left|\int u_j(1+a_ju_j)\,\rd\mu^{(j)}\right|=|a_j|\int u_j^2\,\rd\mu^{(j)}.
\end{aligned}
\]
Since $|a_j|\le1$ and $|u_j|\le1$, we have
$0\le1+a_ju_j\le2$; hence
$
 \int u_j^2\,\rd\mu
 \le 2\int u_j^2\,\rd\mu^{(j)}.
$
Using $2u_j^2=1+\cos(4\pi\lambda_jx)$ and the fact that
$\mu$ is a probability measure, we obtain
\[
\begin{aligned}
 4|\widehat\mu(\lambda_j)|
 \ge 2|a_j|\int u_j^2\,\rd\mu=|a_j|\bigl(1+\widehat\mu(2\lambda_j)\bigr)\ge |a_j|-|\widehat\mu(2\lambda_j)|.
\end{aligned}
\]
This proves \eqref{eq:deletion}. The same proof applies to $\mu_N$
for $j\le N$, using the finite product with its $j$th factor omitted.

Finally, uniqueness at zero also makes the $\lambda_j$
(and hence the $2\lambda_j$) pairwise distinct. Applying the
triangle inequality in $\ell^s$ to \eqref{eq:deletion}, we get
\[
 \|a\|_{\ell^s}
 \le 4\| (\widehat\mu(\lambda_j))_j\|_{\ell^s}
    +\|(\widehat\mu(2\lambda_j))_j\|_{\ell^s}
 \le5\|(\widehat\mu(k))_{k\ge1}\|_{\ell^s},
\]
and similarly for the finite products.
\end{proof}

The two-frequency bound \eqref{eq:deletion} gives necessity for the
scalar criterion, and summing the word expansion gives sufficiency
under the same hypothesis of uniqueness at zero.

\begin{proposition}\label{prop:scalar-nozero}
Suppose that only the zero word represents zero.
For $1\le s<\infty$, the products satisfy
\begin{equation}\label{eq:scalar-upper}
 \sum_{k\in\Z}|\widehat{\mu_N}(k)|^s
       \le\prod_{j\le N}(1+|a_j|^s),\qquad
 \sum_{k\in\Z}|\widehat\mu(k)|^s
       \le\prod_{j\ge1}(1+|a_j|^s).
\end{equation}
Thus $(\widehat\mu(k))_{k\in\Z}\in\ell^s$ exactly when $a\in\ell^s$.
For $1<s<\infty$, these conditions are also equivalent to
$\widehat\mu\in L^s(\R)$ for the representative on $[0,1)$.
\end{proposition}

\begin{proof}
For fixed $N$ and $v=(v_1,\ldots,v_N)\in[0,1]^N$, define
\[
 P_{N,v}(x)=\prod_{j=1}^N\bigl(1+v_j\cos(2\pi\lambda_jx)\bigr),
 \qquad
 K_v(k)=\widehat{P_{N,v}\,dx}(k)
 =\int_{\T}P_{N,v}(x)\e^{-2\pi ikx}\,\rd x.
\]
Equivalently, expanding each cosine into its two exponential terms gives
\[
 K_v(k)=
 \sum_{\substack{\varepsilon\in\{-1,0,1\}^N\\
                  \sum_{j=1}^N\varepsilon_j\lambda_j=k}}
 2^{-\#\{j:\varepsilon_j\ne0\}}
 \prod_{\{j:\varepsilon_j\ne0\}}v_j,
\]
where an empty product is understood to be $1$. In particular,
$K_v(k)\ge0$. For each $k$, the weights $2^{-\#\{j:\varepsilon_j\ne0\}}$
of the words representing $k$ sum to $K_{\boldsymbol 1}(k)\le1$,
since the full-amplitude product is a probability. Put $b_j=|a_j|^s$.
In $K_{|a|}$ and $K_b$, the amplitude vectors are truncated at $N$.
Convexity of $t\mapsto t^s$, adding the missing weight at zero, gives
\[
 |\widehat{\mu_N}(k)|^s\le K_{|a|}(k)^s\le K_b(k).
\]
Summing $K_b(k)$ in $k$ evaluates its trigonometric polynomial at $x=0$
and gives $\prod_{j\le N}(1+b_j)$. This proves the finite bound, and
coefficientwise convergence and Fatou prove the
infinite bound. The converse on the lattice follows from
\eqref{eq:deletion}.

For the passage to the real line, take $1<s<\infty$ and write
$c_\ell=\widehat{\mu_N}(\ell)$ for $\ell\in\Z$.
The finite density is a trigonometric polynomial. Integrating each of
its terms on $[0,1)$ gives, for $|u|\le1/2$ and $k\in\Z$,
\[
 \widehat{\mu_N}(k+u)=\sum_{\ell\in\Z} c_\ell m_u(k-\ell),\qquad
 m_u(n)=\frac{1-\e^{-2\pi i u}}{2\pi i(n+u)},
\]
where $m_0(0)=1$ by continuity. For $n\ne0$ one has
$(n+u)^{-1}=n^{-1}+O(n^{-2})$ uniformly in $u$, and $|m_u(0)|\le1$.
The discrete Hilbert transform, convolution with the principal-value
kernel $1/n$, is bounded on $\ell^s(\Z)$ for $1<s<\infty$
\cite[Theorem~1.1]{BanuelosKwasnicki}. Young's inequality for the
summable error therefore gives $\|c*_{\Z}m_u\|_{\ell^s}\le C_s\|c\|_{\ell^s}$
uniformly in $u$. Integration yields
$\|\widehat{\mu_N}\|_{L^s(\R)}\le C_s\|c\|_{\ell^s}$.

If $a\in\ell^s$, \eqref{eq:scalar-upper} gives
$(\widehat\mu(k))_k\in\ell^s$. For the Fej\'er kernel $F_M$ of
integral one and degree $M-1$, positivity and H\"older give
\[
 M\mu(\{0\})\le\int F_M\rd\mu
 \le\sum_{|k|<M}|\widehat\mu(k)|=O(M^{1-1/s}).
\]
Thus the representative $x\mapsto\e^{-2\pi i\xi x}$ is continuous
$\mu$-almost everywhere on $\T$ for each real $\xi$. Weak convergence
then implies $\widehat{\mu_N}(\xi)\to\widehat\mu(\xi)$. Fatou and the
uniform finite bound give $\widehat\mu\in L^s(\R)$. Finally,
\eqref{eq:sample} takes the real-line scalar condition back to the lattice.
\end{proof}

If $a_j=0$ for every $j$, then $P_N\equiv1$ and $\mu=dx$, the normalized
Lebesgue measure on $\T$. On $\R$ this measure is represented by
$\ind_{[0,1)}\,dx$, so
\[
 \widehat\mu(\xi)=\int_0^1\e^{-2\pi i\xi x}\,dx
 =\e^{-\pi i\xi}\frac{\sin(\pi\xi)}{\pi\xi}
\]
with value $1$ at $\xi=0$. Its only nonzero lattice coefficient is
$\widehat\mu(0)=1$, yet $\widehat\mu\notin L^1(\R)$. Hence the
real-line assertion requires $s>1$.

The coefficient of $|a_j|^s$ in \eqref{eq:scalar-upper} is optimal for
each $1\le s<\infty$, even under \eqref{eq:super}. Indeed, for
$\lambda_j=2^{j-1}$, $a_j=1$, the finite density is
the Fej\'er kernel of order $2^N$ by the sine duplication formula.
Its coefficients are $(1-|k|/2^N)_+$, where $u_+=\max(u,0)$, so their
$s$th powers sum to a quantity asymptotic to $2^{N+1}/(s+1)$ as
$N\to\infty$. An upper bound $(1+K)^N$ therefore requires $K\ge1$.

The two-frequency estimate \eqref{eq:deletion} and the scalar upper
bound \eqref{eq:scalar-upper} also give a lower bound for
$\log L_s(\mu)$ when $s\ge2$. We first prove an estimate for
an arbitrary probability measure on $\T$.

\begin{lemma}\label{lem:scalar-lower}
Let $2\le s<\infty$ and let $n_1,\ldots,n_M$ be positive integers.
Suppose no nonzero word $\varepsilon\in\{-1,0,1\}^M$ satisfies
$\sum_{j=1}^M\varepsilon_j n_j=0$. Then every probability measure $\nu$ on $\T$ satisfies
\[
 \log L_s(\nu)\ge \tfrac12\,4^{1-s}
                  \sum_{j=1}^M |\widehat\nu(n_j)|^s .
\]
Consequently, if $(\lambda_j)$ satisfies uniqueness at zero, then
\begin{equation}\label{eq:collision-lower}
 \log L_s(\mu_N)\ge2\cdot20^{-s}\sum_{j=1}^N|a_j|^s,\qquad
 \log L_s(\mu)\ge2\cdot20^{-s}\sum_{j\ge1}|a_j|^s .
\end{equation}
\end{lemma}

\begin{proof}
If $L_s(\nu)=\infty$, the first inequality is immediate. Otherwise,
put $p=s'$, $b_j=|\widehat\nu(n_j)|$ and $t_j=4^{1-s}b_j^{s-1}$.
Take $\phi_j=\arg\widehat\nu(n_j)$ when $b_j>0$ and $\phi_j=0$ otherwise.
Then $v_j(x)=\cos(2\pi n_jx+\phi_j)$ satisfies $\int v_j\,\rd\nu=b_j$.
Put $Q=\prod_{j=1}^M(1+t_jv_j)$ and
$Q_0=\prod_{j=1}^M(1+t_j\cos(2\pi n_jx))$. A word in the expansion of $Q$
has the same coefficient modulus as the corresponding word in $Q_0$.
Since all word weights for $Q_0$ are nonnegative, the triangle
inequality gives $|\widehat Q(k)|\le\widehat{Q_0}(k)$ for every $k$,
even in the presence of collisions. Applying \eqref{eq:scalar-upper}
to $Q_0$ at exponent $p$ gives
\[
 \|\widehat Q\|_{\ell^p}\le\|\widehat{Q_0}\|_{\ell^p}
 \le\prod_j(1+t_j^p)^{1/p}.
\]
Fourier expansion and H\"older give $\int Q\,\rd\nu\le L_s(\nu)
\|\widehat Q\|_{\ell^p}$. All factors of $Q$ are positive since $t_j\le1/4$.

Combining this bound with Jensen's inequality
$\int\log Q\,\rd\nu\le\log\int Q\,\rd\nu$ gives
\[
 \log L_s(\nu)\ge
 \sum_j\left(\int\log(1+t_jv_j)\,\rd\nu-\frac1p\log(1+t_j^p)\right)
 \ge\sum_j\left(t_jb_j-t_j^2-\frac1p t_j^p\right).
\]
The second inequality uses $\log(1+u)\ge u-u^2$ for $|u|\le1/2$,
$|v_j|\le1$ and $\log(1+t_j^p)\le t_j^p$.
Since $t_j^p=t_jb_j/4$ and $t_j^2\le t_jb_j/4$ for $s\ge2$ and $b_j\le1$,
each summand on the right is at least $t_jb_j/2$.

Doubling the frequencies doubles the value of each word, so uniqueness
at zero also holds for $(2\lambda_j)$.
For $\nu=\mu_N$ or $\mu$, apply the first assertion to each list,
initially truncating at a finite index $J$ (with $J\le N$ for $\mu_N$).
For $d\in\{1,2\}$, this gives
\[
 \sum_{j\le J}|\widehat\nu(d\lambda_j)|^s
 \le 2\cdot4^{s-1}\log L_s(\nu).
\]
By \eqref{eq:deletion} and the triangle inequality in $\ell^s$,
$\|(a_j)_{j\le J}\|_{\ell^s}\le 5(2\cdot4^{s-1}\log L_s(\nu))^{1/s}$.
Taking $J=N$ or letting $J\to\infty$ proves \eqref{eq:collision-lower}.
\end{proof}

\subsection{The finite-product estimate}\label{sec:dyadic}
A dyadic estimate and a recurrence for the positive Gram kernels of
the finite Riesz products give an upper bound for the lattice operator norm.
Together with the scalar lower bound of Lemma~\ref{lem:scalar-lower},
this yields the two-sided estimates of Proposition~\ref{prop:quant}.

We first reduce the operator estimate to a quadratic form. For
\(e_n(x)=\e^{2\pi inx}\), the Gram matrix in \(L^2(\mu_N)\) has entries
\[
 G_N(m,n)=\int_{\T}\overline{e_m(x)}e_n(x)\rd\mu_N(x)
          =\widehat{\mu_N}(m-n),\qquad m,n\in\Z.
\]
For every finitely supported complex sequence \(c=(c_n)\), expanding
the square gives
\[
 \left\|\sum_n c_ne_n\right\|_{L^2(\mu_N)}^2
 =\sum_{m,n}\overline{c_m}c_n\,G_N(m,n).
\]
By duality, bounding this quadratic form by
\(A_N\|c\|_{\ell^{s'}}^2\) for all such \(c\) is equivalent to
\(\mathcal D_s(\mu_N)\le A_N^{1/2}\).
We group the signed words representing \(m-n\) according to the
largest occupied frequency and the length of the run of opposite
signs immediately below it. Condition \eqref{eq:super} controls the
size of each resulting frequency difference, and a dyadic estimate
bounds the sum over the groups. The argument does not require
divisibility of consecutive frequencies.

Fix \(2<s<\infty\) and put \(p=s'\).
For an integer shift \(U\), translate every interval in the standard
dyadic grid on \(\Z\) by \(U\). At scale \(k\ge0\), the translated
intervals of length \(2^k\) are
\[
I=\{a,a+1,\ldots,a+2^k-1\},
\qquad a=U+2^k m,\quad m\in\Z.
\]
We use the same shift \(U\) at every scale, so the intervals remain nested.
For \(k\ge1\), an interval \(I\) of length \(2^k\) is the disjoint union
of its left and right halves, each of length \(2^{k-1}\):
\[
I_-=\{a,\ldots,a+2^{k-1}-1\},
\qquad
I_+=\{a+2^{k-1},\ldots,a+2^k-1\}.
\]
The next lemma controls the contributions from the two halves of dyadic
intervals across all scales by the deficit \(1-\|c\|_{\ell^2}^{2p}\),
uniformly over translations of the grid.
\begin{lemma}\label{lem:tree}
Let \(c=(c_n)_{n\in\Z}\) be a sequence of nonnegative real numbers
with only finitely many nonzero terms, and suppose that
\(\|c\|_{\ell^p}=1\).
Fix \(U\in\Z\) and use the dyadic grid translated by \(U\) as above. Set 
\[
 d=\|c\|_{\ell^2}^2,\qquad m_I=\sum_{n\in I}c_n^p,\qquad
 A_k=\sum_{|I|=2^k}(m_{I_-}m_{I_+})^{1/p}\quad(k\ge1).
\]
With \(T_p=p/(2(2-p))\), independently of the grid, one has
\begin{equation}\label{eq:deficit}
 d^p+T_p^{-1}\sum_{k\ge1}A_k^p\le1.
\end{equation}
\end{lemma}

\begin{proof}
At a fixed level the masses \(m_I\) sum to one. Applying Jensen's inequality
to $(m_{I_-}m_{I_+})^{1/p}/m_I$ with weights $m_I>0$ gives
\[
 A_k^p\le\sum_{|I|=2^k}\frac{m_{I_-}m_{I_+}}{m_I^{p-1}},
\]
with zero summands when \(m_I=0\). Put \(\alpha=3-p>1\).
For $0\le t\le1$, convexity in the exponent gives
$t^\alpha\le(2-\alpha)t+(\alpha-1)t^2$, and hence
\[
 1-t^\alpha-(1-t)^\alpha\ge2(\alpha-1)t(1-t).
\]
Substituting $t=m_{I_-}/m_I$ bounds each summand by
$(m_I^\alpha-m_{I_-}^\alpha-m_{I_+}^\alpha)/(2(2-p))$.
Sum from level one to any finite top level. Interior terms cancel and
the sum of top masses to the power \(\alpha\) is at most one. Writing
\(m_n=c_n^p\) for a leaf mass, we obtain
\[
 \sum_{k\ge1}A_k^p\le\frac{1}{2(2-p)}\Bigl(1-\sum_n m_n^\alpha\Bigr).
\]
Set \(\beta=2/p\). Then \(d=\sum_n m_n^\beta\) and
\(\alpha-1=p(\beta-1)\). From \(1-z^p\le p(1-z)\) on \([0,1]\),
\[
 \sum_n m_n(1-m_n^{\alpha-1})
   \le p\sum_n m_n(1-m_n^{\beta-1})=p(1-d).
\]
Since \(0\le d\le1\), we have \(d^p\le d\). These estimates give
\eqref{eq:deficit}.
\end{proof}

For \(1\le j\le N\), define \(\mu_j^+\) by taking the first \(j\)
factors in \eqref{eq:product} and replacing each amplitude \(a_i\)
by \(|a_i|\):
\[
\rd\mu_j^+(x)
=\prod_{i=1}^{j}\bigl(1+|a_i|\cos(2\pi\lambda_i x)\bigr)\,\rd x.
\]
For \(j=0\), set \(\mu_0=\mu_0^+=dx\).
The word expansion gives
$|\widehat{\mu_j}(k)|\le K_j(k):=\widehat{\mu_j^+}(k)$, with $K_0=\delta_0$.
Here $\delta_t(k)=\ind_{\{t\}}(k)$ for $k,t\in\Z$.
Define
\[
 B_j=\sup_{\|c\|_{\ell^p}=1}
       \sum_{m,n\in\Z}K_j(m-n)c_m\overline{c_n},
\]
initially over finitely supported sequences. The quadratic form is the
squared \(L^2(\mu_j^+)\) norm of the trigonometric polynomial with
coefficients \(c_m\). Parseval and \(\|c\|_2\le\|c\|_p\) give
\(B_j\le\|d\mu_j^+/dx\|_\infty<\infty\) and \(B_0=1\). Moreover,
\begin{equation}\label{eq:bilinear}
 \left|\sum_{m,n}K_j(m-n)u_m\overline{v_n}\right|
 \le B_j\|u\|_{\ell^p}\|v\|_{\ell^p}.
\end{equation}
The inequality follows by Cauchy--Schwarz in \(L^2(\mu_j^+)\).
It also holds for \(K_j(m-n-t)\) for each integer \(t\), by translating
one input. The nonnegativity of all matrix entries permits restriction
to \(c\ge0\) in computing \(B_j\). Grouping signed words by their largest occupied frequency, we now
establish the recurrence that will control the operator norm.

\begin{lemma}\label{lem:rec}
Assume \eqref{eq:super} and let $2<s<\infty$, with $p=s'$ in the
definition of $B_j$. There is a constant \(C_s\) such that
\[
 B_N^s\le 1+C_s\sum_{j\le N}|a_j|^s B_{j-1}^s .
\]
\end{lemma}

\begin{proof}
\emph{Step 1. Group the signed words and count the groups at each scale.}
Put \(b_i=|a_i|/2\). By the word expansion in
Subsection~\ref{sec:sampling}, \(K_N(k)\) is the sum of the weights
\(\prod_{\varepsilon_i\ne0}b_i\) over the words in $\{-1,0,1\}^N$ of value \(k\).
For a nonzero word let \(j\) be its greatest occupied index. We first
consider \(\varepsilon_j=1\) and obtain the other sign by reflection.
Let \(\ell\) be the number of consecutive digits equal to \(-1\)
immediately below \(j\), with \(0\le\ell\le j-1\), and put
\[
 j_0=j-\ell-1,\qquad
 D=D_{j,\ell}=\lambda_j-\sum_{j_0<i<j}\lambda_i .
\]
Since \(D=\lambda_j-S_{j-1}+S_{j_0}\), we have \(S_{j_0}<D\le\lambda_j\).
The fixed digits contribute \(q_{j,\ell}=b_j\prod_{j_0<i<j}b_i
\le b_j2^{-\ell}\). If \(j_0\ge1\), the first digit below the run is
\(\varepsilon_{j_0}=0\) or \(1\). Summing over both choices and all
digits below \(j_0\) gives the kernel
\[
 G_{j,\ell}(k)=
 \begin{cases}
 K_{j_0-1}(k-D)+b_{j_0}K_{j_0-1}(k-D-\lambda_{j_0}), & j_0\ge1,\\
 \delta_D(k), & j_0=0 .
 \end{cases}
\]
Each nonzero word determines exactly one \(j,\ell\) and top sign. Thus,
pointwise for every \(k\in\Z\),
\[
 K_N(k)=\delta_0(k)+\sum_{j=1}^{N}\sum_{\ell=0}^{j-1}
 q_{j,\ell}\bigl(G_{j,\ell}(k)+G_{j,\ell}(-k)\bigr).
\]
Different classes may contribute at the same \(k\). All such
contributions are added, and the lower kernels \(K_{j_0-1}\) retain
the multiplicities of the remaining digits.
Each translated kernel in \(G_{j,\ell}\), and its reflection, is
supported in
\begin{equation}\label{eq:stopped-shell}
 \tfrac12 D_{j,\ell}\le |k|\le 2D_{j,\ell}.
\end{equation}
For \(j_0\ge1\), the support of \(K_{j_0-1}\) is contained in
\([-S_{j_0-1},S_{j_0-1}]\). Before reflection the support therefore
lies between \(D-S_{j_0-1}\) and \(D+S_{j_0}\), and \(2S_{j_0-1}<S_{j_0}<D\).
For \(j_0=0\) the only point before reflection is \(D\).

Choose a dyadic length \(L_{j,\ell}=2^{r(j,\ell)}\) in
\([4D_{j,\ell},8D_{j,\ell})\). For each fixed \(\ell\) and \(r\),
\begin{equation}\label{eq:scale-count}
 \#\{j:\ell<j\le N,\ r(j,\ell)=r\}\le\ell+3 .
\end{equation}
Indeed, put \(u=2^r/8\), \(n(t)=\#\{i\le N:\lambda_i\le t\}\) and
\(\lambda_0=0\). For every index counted on the left,
\(\lambda_j\ge D_{j,\ell}>u\) and \(\lambda_{j-\ell-1}\le
S_{j_0}<D_{j,\ell}\le2u\). Thus \(n(u)<j\le n(2u)+\ell+1\).
Since \(\lambda_{i+2}>2\lambda_i\), at most two frequencies lie in
\((u,2u]\). This proves \eqref{eq:scale-count} independently of the
number of signed representations of any individual \(k\).

\smallskip\noindent\emph{Step 2. Average over translated grids to bound the quadratic form.}
Fix \(c\ge0\) of finite support with \(\|c\|_{\ell^p}=1\).
Set $L_*=\max_{1\le j\le N,\,0\le\ell<j}L_{j,\ell}$. Use the same shift $U$
at every scale, chosen uniformly from $\{0,\ldots,L_*-1\}$.
For any function $F:\{0,\ldots,L_*-1\}\to\R$, write
\[
\E_U F(U)=\frac{1}{L_*}\sum_{u=0}^{L_*-1}F(u)
\] for its expectation over $U$. 
Write $A_r(U)$ for $A_r$ in Lemma~\ref{lem:tree}
on this grid. Each $L=L_{j,\ell}$ divides $L_*$, so $U$ modulo $L$ is uniform.
For $n<m$ with $m-n\le L/2$, the indices lie in opposite children of
one parent exactly when $(n,m]$ contains a midpoint $U+L/2+hL$, $h\in\Z$.
This occurs for exactly $|m-n|$ residues of $U$ modulo $L$ in either order. With
\(L=L_{j,\ell}\), their probability of being so placed is at least
\(1/16\) whenever \(k=m-n\) satisfies \eqref{eq:stopped-shell}.

For fixed \(j,\ell\), let \(C_U\) be the union
of \((I_-\times I_+)\cup(I_+\times I_-)\) over all intervals \(I\) of
length \(L_{j,\ell}\) in the dyadic grid translated by \(U\).
The positive word expansion gives \(K_{i-1}\le K_i\) pointwise,
hence \(B_{i-1}\le B_i\).
Fix one translated kernel \(H\) in the class \(j,\ell\), including the
possible translate of \(K_0\). By nonnegativity and the crossing probability
just computed,
\[
 \sum_{m,n}H(m-n)c_mc_n
 \le 16\,\E_U\!\sum_{(m,n)\in C_U}H(m-n)c_mc_n
 \le 32 B_{j-1}\E_U A_{r(j,\ell)}(U) .
\]
For the second inequality, the two child restrictions in a parent $I$
have $\ell^p$ norm product $(m_{I_-}m_{I_+})^{1/p}$. Sum \eqref{eq:bilinear}
over parents and both orientations. The bound also applies to reflected kernels since each
\(K_i\) is even. Each \(j,\ell\) contributes at most four such terms,
with coefficients bounded by \(q_{j,\ell}\le b_j2^{-\ell}\).
With \(d=\|c\|_{\ell^2}^2\) and
\[
 W_j(U)=\sum_{\ell=0}^{j-1}2^{-\ell}A_{r(j,\ell)}(U),
\]
it follows that
\[
 \sum_{m,n}K_N(m-n)c_mc_n
 \le \E_U\left(d+C\sum_{j\le N}|a_j|B_{j-1}W_j(U)\right).
\]
For each $U$, Minkowski's inequality and \eqref{eq:scale-count}
give
\[
 \left(\sum_{j\le N}W_j(U)^p\right)^{1/p}
 \le \sum_{\ell\ge0}2^{-\ell}(\ell+3)^{1/p}
       \left(\sum_{r\ge1}A_r(U)^p\right)^{1/p}.
\]
Combining this estimate with \eqref{eq:deficit} of
Lemma~\ref{lem:tree} gives a constant \(M_p>0\) such that
\(d^p+M_p^{-p}\sum_{j\le N}W_j(U)^p\le1\).
H\"older's inequality applied to \(d\) and the coordinates
\(W_j(U)/M_p\) bounds the integrand, uniformly in $U$, by
\(\bigl(1+C_s\sum_{j\le N}|a_j|^s B_{j-1}^s\bigr)^{1/s}\).
Taking the supremum over \(c\) proves the lemma.
\end{proof}

Infinite sums and products below are limits of their partial sums and
products, with $+\infty$ allowed.

\begin{proposition}\label{prop:quant}
Let $2<s<\infty$, and let $\mu_N$ be the finite Riesz products
in \eqref{eq:product}, with $a_j\in[-1,1]$ and positive integer
frequencies satisfying \eqref{eq:super}. Let $\mu$ be their weak
limit on $\T$. There exists a constant $0<C_s<\infty$, depending
only on $s$, such that, for every $N\ge1$,
\begin{equation}\label{eq:quant}
 \mathcal D_s(\mu_N)
 \le\prod_{j=1}^{N}\bigl(1+C_s|a_j|^s\bigr)^{1/(2s)}.
\end{equation}
Moreover,
\begin{equation}\label{eq:log-growth}
 2\cdot20^{-s}\sum_{j=1}^{N}|a_j|^s
 \le\log L_s(\mu_N)
 \le\log\mathcal D_s(\mu_N)
 \le\frac{1}{2s}\sum_{j=1}^{N}\log\bigl(1+C_s|a_j|^s\bigr).
\end{equation}
For the limit measure,
\[
 2\cdot20^{-s}\sum_{j=1}^{\infty}|a_j|^s
 \le\log L_s(\mu)
 \le\log\mathcal D_s(\mu)
 \le\frac{1}{2s}\sum_{j=1}^{\infty}\log\bigl(1+C_s|a_j|^s\bigr).
\]
\end{proposition}

\begin{proof}[Proof of Proposition~\ref{prop:quant}]
Induction using Lemma~\ref{lem:rec} yields
$
 B_N^s\le \prod_{j\le N}(1+C_s|a_j|^s).
$
Indeed, the difference of consecutive products equals
\(C_s|a_j|^s\prod_{i<j}(1+C_s|a_i|^s)\).
For every finitely supported complex sequence \(c\), the entrywise
bound \(|\widehat\mu_N(k)|\le K_N(k)\) gives
\[
 \left\|\sum_n c_n\e^{2\pi inx}\right\|_{L^2(\mu_N)}^2
 \le \sum_{m,n}K_N(m-n)|c_m|\,|c_n|\le B_N\|c\|_{\ell^p}^2 .
\]
Duality gives \(\mathcal D_s(\mu_N)^2\le B_N\), proving \eqref{eq:quant}.

Under \eqref{eq:super},
Remark~\ref{rem:zero-word}\textup{(\ref*{rem:zero-word-zero})}
gives the uniqueness at zero required in Lemma~\ref{lem:scalar-lower}.
That lemma gives the first inequality in
\eqref{eq:log-growth}, testing on $g=1$ gives the second, and
\eqref{eq:quant} gives the third. For the limit measure set
\(M=\sup_N\mathcal D_s(\mu_N)\). If \(M<\infty\), the dual bound
\(\|P\|_{L^2(\mu_N)}\le M\|c\|_{\ell^{s'}}\) for
\(P(x)=\sum_k c_k\e^{2\pi ikx}\) passes to \(\mu\) by weak convergence,
since \(|P|^2\) is continuous on \(\T\). Duality then gives
\(\mathcal D_s(\mu)\le M\), an inequality that also holds when
\(M=\infty\). Taking the supremum in \eqref{eq:quant} proves the
limit upper bound. The limit lower bound is \eqref{eq:collision-lower},
and the test \(g=1\) gives \(L_s(\mu)\le\mathcal D_s(\mu)\).
\end{proof}

Under \eqref{eq:sep}, the exact scalar norms at finite stages and in
the limit are given by the product formula \eqref{eq:moment}.

\begin{proof}[\normalfont\bfseries Proof of Theorem~\ref*{thm:main}]
\phantomsection\label{proof:main}Fix \(2<s<\infty\).

\smallskip\noindent\textbf{\(\eqref{eq:extension}\Rightarrow\eqref{eq:scalar}\).}
If \eqref{eq:extension} holds, take \(g=1\). Since \(\mu\) has mass one,
this gives \eqref{eq:scalar}.

\smallskip\noindent\textbf{\(\eqref{eq:scalar}\Rightarrow\eqref{eq:sum}\).}
By Remark~\ref{rem:zero-word}\textup{(\ref*{rem:zero-word-zero})},
\eqref{eq:super} implies that only the zero word represents zero.
Proposition~\ref{prop:scalar-nozero} therefore gives \eqref{eq:sum}
from \eqref{eq:scalar}.

\smallskip\noindent\textbf{\(\eqref{eq:sum}\Rightarrow\eqref{eq:extension}\).}
Assume \eqref{eq:sum}.
The limit estimate in Proposition~\ref*{prop:quant} gives
\[
 \mathcal D_s(\mu)\le
 \exp\!\left(\frac{C_s}{2s}\sum_{j\ge1}|a_j|^s\right)<\infty .
\]
By (\ref*{eq:mod}), applying the lattice estimate to
$g(x)\e^{-2\pi iux}$ and integrating over $0\le u<1$ gives
$\mathcal C_s(\mu)\le\mathcal D_s(\mu)<\infty$.
This proves \(\eqref{eq:sum}\Rightarrow\eqref{eq:extension}\)
and completes the equivalence. Duality with $s=p'$ gives the
restriction criterion for $1<p<2$.
\end{proof}

\begin{remark}
Theorem~\ref{thm:main} also holds if the $j$th cosine is replaced by
$u_j(x)=\cos(2\pi\lambda_j x+\alpha_j)$ with arbitrary $\alpha_j\in\R$.
Indeed, each signed word acquires the factor
$\exp(i\sum_j\varepsilon_j\alpha_j)$ of modulus one. The absolute
majorant $\widehat{\mu_N^+}$ thus gives the same weak convergence and
the same Gram upper bound as above. For necessity, write $\eta$ for the
shifted product and $\eta^{(j)}$ for its limit with factor $j$ deleted.
Again $\int u_j\rd\eta^{(j)}=0$ and $\eta\le2\eta^{(j)}$. Hence
\[
 |\widehat\eta(\lambda_j)|\ge\left|\int u_j\rd\eta\right|
 =|a_j|\int u_j^2\rd\eta^{(j)}
 \ge \frac{|a_j|}{4}
       \bigl(1+\operatorname{Re}(\e^{-2i\alpha_j}\widehat\eta(2\lambda_j))\bigr).
\]
The last inequality uses $2u_j^2=1+\cos(4\pi\lambda_jx+2\alpha_j)$
and $\eta\le2\eta^{(j)}$.
This gives \eqref{eq:deletion} for $\eta$, and sampling proves the
necessity of $a\in\ell^s$.
\end{remark}

\subsection{The quadratic endpoint and the density of the measure}\label{sec:quadratic}

Peyri\`ere studied the dyadic frequencies $2^j$ in
\cite[Section~4.1]{Peyriere}. When each integer has at most one signed
representation, G.~Ritter \cite[Proposition~4.9]{GRitter} gives the $\ell^2$ dichotomy and
$L^2$ convergence of the finite products in the absolutely continuous
case. For the cosine products considered here, uniqueness at zero
suffices for convergence in every finite $L^r$ in that case.
Under the same hypothesis, absolute summability of the amplitudes
implies a continuous density \cite[Proposition~4.13]{GRitter}.
We show that even essential boundedness of the density forces
absolute summability.

\begin{proposition}\label{prop:end}
Suppose that only the zero word represents zero for the positive integer
frequencies $(\lambda_j)$. The following assertions hold.
\begin{enumerate}
\item[\textup{(1)}] If $a\notin\ell^2$, then $\mu$ is singular with respect
to normalized Lebesgue measure $dx$ on $\T$. If $a\in\ell^2$, then
$\mu=w\,dx$ is equivalent to $dx$, and $P_N\to w$ in every $L^r(\T)$,
$1\le r<\infty$.
\item[\textup{(2)}] The scalar quadratic endpoint is characterized by
\[
 \widehat\mu\in L^2(\R)\quad\Longleftrightarrow\quad a\in\ell^2 .
\]
\item[\textup{(3)}] The measure $\mu$ has a bounded density if and only if
$a\in\ell^1$.
\item[\textup{(4)}] The $L^2(\mu)\to L^2(\R)$ extension estimate holds
if and only if $a\in\ell^1$. In this case, writing $\mu=w\,dx$, its
optimal norm is
\[
 \mathcal C_2(\mu)=\|w\|_\infty^{1/2}.
\]
\end{enumerate}
\end{proposition}

\begin{proof}
We first prove \textup{(1)} and \textup{(2)}.
Put $u_j(x)=\cos(2\pi\lambda_j x)$ and
$V_N=\sum_{j\le N}a_j^2$. First suppose $V_N\to\infty$.
Under $dx$ the sums $\sum_{j\le N}a_ju_j$ and
$\sum_{j\le N}a_j^2\cos(4\pi\lambda_jx)$ have mean zero
and squared $L^2$ norms at most $V_N/2$, by orthogonality. Along a
subsequence $V_{N_l}\ge 2^l$ each sum divided by $V_{N_l}$ tends to
zero almost everywhere, by Chebyshev and Borel--Cantelli. Since
$u_j^2=(1+\cos(4\pi\lambda_jx))/2$ and
$\log(1+t)\le t-t^2/8$ for $-1\le t\le1$ (with $\log0=-\infty$),
we have $V_{N_l}^{-1}\log P_{N_l}\le-1/16+o(1)$ almost everywhere for $dx$.
Thus $P_{N_l}\to0$ there.
For each $N$, deleting the first $N$ factors gives a tail probability
$\mu_{>N}$ with $\mu=P_N\mu_{>N}$, by weak convergence on the circle.
If $w\,dx$ is the absolutely continuous part of $\mu$, then
\[
 \int_{\{P_N>0\}}\frac{w}{P_N}\,dx
 \le\int_{\{P_N>0\}}\frac{1}{P_N}\rd\mu\le1 .
\]
Each $P_N$ has only finitely many zeros. Fatou along the subsequence
forces $w=0$ almost everywhere, proving singularity.

Now assume $a\in\ell^2$. For $1<r<\infty$ and $t\in[-1,1]$, let
$m_r(t)=((1+t)^r+(1-t)^r)/2$. The chord bound for the convex function
$u\mapsto(1+tu)^r$ on $[-1,1]$ gives
\[
 (1+tu)^r\le m_r(t)(1+du),\qquad
 d=\frac{(1+t)^r-(1-t)^r}{(1+t)^r+(1-t)^r}.
\]
Since $|d|\le1$, the product of the normalized factors has integral
one. Thus $\|P_N\|_r^r\le\prod_{j\le N}m_r(a_j)$ uniformly in $N$,
because $m_r(t)=1+O_r(t^2)$ near zero. Choose $J$ with $|a_j|\le1/4$
for $j>J$, and put $P=P_J$. By orthogonality
$f=\sum_{j>J}a_ju_j$ converges in $L^2(dx)$, while
$H=\sum_{j>J}(\log(1+a_ju_j)-a_ju_j)$ converges uniformly.
It follows that $P_N\to w=P\exp(f+H)$ in measure. The uniform
$L^{2r}$ bound gives convergence in $L^r$ for every $1\le r<\infty$.
Consequently $d\mu=w\,dx$ and $w>0$ almost everywhere. In particular,
$w\in L^2(\T)$. Extending its representative on $[0,1)$ by zero
and applying Plancherel gives $\widehat\mu\in L^2(\R)$.
Conversely, suppose that $\widehat\mu\in L^2(\R)$ and let
$h\in L^2(\R)$ be its inverse Fourier transform in the Plancherel sense.
By uniqueness of the Fourier transform on tempered distributions, the
real-line representative of $\mu$ equals $h\,dx$. Hence $\mu$ is
absolutely continuous on $\T$. Since $\mu$ has mass one, the singularity
proved in \textup{(1)} for $a\notin\ell^2$ forces $a\in\ell^2$.

It remains to prove \textup{(3)} and \textup{(4)}.
For any finite positive measure, extension at two forces an $L^2$
density by testing on $1$. Plancherel and tests on indicators give
$\int_Bw^2\,dx\le C^2\int_Bw\,dx$ for every Borel set $B$,
so $w\le C^2$ almost everywhere. Conversely, Plancherel gives the
bound with $C=\|w\|_\infty^{1/2}$. If $a\in\ell^1$, then
$\sup_N\|P_N\|_\infty\le\prod_j(1+|a_j|)<\infty$, and the same bound
passes to $w$ by the $L^1$ convergence in \textup{(1)}.

For the converse suppose that $w\in L^\infty$. The scalar criterion
gives $a\in\ell^2$, so $w=P\exp(f+H)$ as above. Fix $t=1/2$ and
let $F$ be a finite subset of the indices $j>J$ with $a_j\ne0$ and
$2\lambda_j>S_J$. Write
\[
 Q=\prod_{j\in F}(1+t\operatorname{sgn}(a_j)u_j).
\]
Both $Q$ and $PQ$ are probability densities. For $j\in F$, let $R_j$
be $PQ$ with its $j$th factor deleted. Then $\int u_jR_j\,dx=0$ by
uniqueness at zero. Let $R_j^*$ be $R_j$ with every retained amplitude
set to one. Each word representing $2\lambda_j$ in the expansion of $R_j$
uses an index in $F\setminus\{j\}$ since $2\lambda_j>S_J$. Its weight
therefore contains a factor of modulus $t/2$.
Comparing its weight with that in $R_j^*$ gives
$|\widehat R_j(2\lambda_j)|\le t\widehat{R_j^*}(2\lambda_j)\le t$,
since $R_j^*\,dx$ is a probability measure. Using $2u_j^2=1+\cos(4\pi\lambda_jx)$ gives
\[
 \operatorname{sgn}(a_j)\int u_jPQ\,dx
 =t\int u_j^2 R_j\,dx\ge \tfrac12t(1-t).
\]
For $j>J$ outside $F$, uniqueness at zero likewise gives
$\int u_jPQ\,dx=0$. Pairing the $L^2(dx)$ series for $f$ with the
polynomial $PQ$ now gives
\[
 \tfrac12t(1-t)\sum_{j\in F}|a_j|
 \le \int fPQ\,dx
 \le \log\|w\|_\infty+\|H\|_\infty+1/\e.
\]
For the final inequality, integrate $f=\log w-H-\log P$ and use
$P\log P\ge-1/\e$ and $\int Q\,dx=1$. The finitely many zeros of $P$
have Lebesgue measure zero. Frequencies are distinct, so only finitely
many indices satisfy $2\lambda_j\le S_J$. Taking the supremum over
$F$ proves $a\in\ell^1$.
\end{proof}

\subsection{Point-mass limits of normalized Riesz products}\label{sec:resonance}
The ratio bound $\lambda_{j+1}\ge 2\lambda_j$ implies
\eqref{eq:super} by geometric summation and thus suffices for
Theorem~\ref{thm:main}.
The following counterexample shows that for any $1<q<2$, the ratio bound
$\lambda_{j+1}\ge q\lambda_j$ cannot replace \eqref{eq:super} in
Theorem~\ref{thm:main}, even if the finite products are normalized to have mass one.
Keep the notation $P_n$ of \eqref{eq:product}.
When a nonzero signed word represents zero, the mass \(\int_\T P_n\,dx\)
may depend on \(n\). Dividing by this mass gives a probability measure.

\begin{proposition}\label{prop:resonance}
Let \(1<q<2\), and choose an integer \(m\ge3\) such that
\(2-2^{2-m}\ge q\). For every \(s>m\) there are frequencies with
\(\lambda_{n+1}\ge q\lambda_n\) and positive amplitudes in \(\ell^s\)
for which \(\int_{\T}P_n\rd x\to\infty\). The probability measures
\(P_n\rd x/\int_{\T}P_n\rd x\) converge weakly on \(\T\) to \(\delta_0\).
\end{proposition}

\begin{proof}
Put \(H=2^{m-1}-1\), choose an integer \(B>8(H+1)\), and set
\(L_j=B^j\). Block \(j\) consists of the frequencies
\[
   L_j,\,2L_j,\,\ldots,\,2^{m-2}L_j,\,HL_j+1.
\]
The last ratio within the block exceeds \(H/2^{m-2}\ge q\), and the
ratio between consecutive blocks exceeds \(2\).
Give every factor in block \(j\) amplitude
\(d_j=\tfrac12(j+1)^{-\alpha}\), where \(1/s<\alpha<1/m\).
There are $m$ factors in each block, so $\sum_n|a_n|^s=m\sum_{j\ge1}d_j^s<\infty$.
In the Fourier expansion of the block product \(U_j\), the terms of
frequency \(0,\pm1\) form
\[
   V_j(x)=1+t_j\cos(2\pi x),\qquad t_j=2(d_j/2)^m.
\]
Indeed, the powers \(1,2,\ldots,2^{m-2}\) have sum \(H\). A signed word
on these powers represents \(\pm H\) only if every digit has the same nonzero sign,
and only the zero word represents zero. All other
block frequencies have absolute value at least \(L_j-1\).

Consider a partial product with \(N\) complete blocks and possibly a
prefix of block \(N+1\). Put \(J=\lceil\log_B(8(N+2))\rceil+1\).
For \(j\ge J\) the total of all frequencies in earlier blocks is at
most \(\sum_{i<j}(2HL_i+1)<L_j/2\). In any word involving a block $j\ge J$ with a
frequency from \(U_j-V_j\), take the last such block. Later blocks
contribute at most \(N+1\) in absolute value through their low modes.
The word therefore has frequency of absolute value at least
\(L_j/2-(N+2)>1\). The same argument
applies to the incomplete final block, whose only low mode is its
constant term \(1\). Thus the mass and the first cosine moment equal
those of
\[
    W_N=\prod_{i<J}U_i\prod_{j=J}^N V_j
\]
for all large \(N\).

The first product lies between \(\exp(-C_mJ)\) and \(\exp(C_mJ)\).
Write \(|x|_{\T}\) for the distance to \(0\). For fixed
\(0<\varepsilon<1/2\), the ratio of \(\prod_{j=J}^N V_j\) at any
point with \(|x|_{\T}\ge\varepsilon\) to its value at any point with
\(|x|_{\T}\le\varepsilon/2\) is at most
\(\exp(-c_\varepsilon\sum_{j=J}^N t_j)\), by monotonicity of cosine
on \([0,\pi]\). The ratio of the $W_N\,dx$ mass on $|x|_{\T}\ge\varepsilon$
to that on $|x|_{\T}\le\varepsilon/2$ is therefore at most
$\varepsilon^{-1}\exp(2C_mJ-c_\varepsilon\sum_{j=J}^N t_j)$.
It tends to zero because $\sum_{j=J}^N t_j\asymp N^{1-m\alpha}$ and $J=O(\log N)$.
Also \(V_j\ge1+t_j/2\) on \(|x|_{\T}\le1/6\), giving
\(\int_{\T}W_N\rd x\to\infty\). The normalized first cosine moment of
the original product therefore tends to \(1\). Since \(1-\cos(2\pi x)\)
is strictly positive off \(0\), the asserted weak convergence follows.
\end{proof}

\section{Local extension and convolution powers}\label{sec:applications}
\label{app:applications}

Multilinear extension estimates control products of Fourier transforms
and may hold beyond the range supplied by individual linear estimates.
For smooth submanifolds, transversality underlies multilinear
restriction estimates. Zhang \cite[Section~1, (1-8) and (1-18)]{ZhangBL}
obtains such estimates on balls of radius $R$ with a power of $\log R$
as the loss. For singular measures, suitable integrability of the
convolution density
gives a sufficient condition \cite[Section~1.2 and Proposition~3.4]{OdO}.
For Riesz products on common frequencies satisfying \eqref{eq:sep},
we characterize the admissible exponents $2<s<\infty$ by summability
of the coordinatewise products of the amplitudes.
We call the criterion \emph{local} because restricting each factor to
any Borel set of positive mass preserves the full range of exponents,
with the Fourier norm taken over all of $\R$.
Our examples give bilinear extension with singular convolution even
when neither factor has a finite linear extension exponent.
They also give linear extension at $s=2n$ when the $n$-fold convolution
density is essentially unbounded.

\subsection{An exact local multilinear criterion}\label{app:multilinear}

Fix common positive integer frequencies satisfying \eqref{eq:sep}.
For a real sequence $d=(d_j)_{j\ge1}$ with $|d_j|\le1$, let $\nu_d$
be the Riesz product on $\T$ given by Lemma~\ref{lem:weak-limit} with
amplitudes $d$.
Let $m\ge1$ be an integer. For real amplitude sequences $a^{(i)}=(a_{i,j})_{j\ge1}$ with
$|a_{i,j}|\le1$, set $\mu_i=\nu_{a^{(i)}}$ for $1\le i\le m$.
Write $b=(b_j)_{j\ge1}$, where $b_j=\prod_{i=1}^m a_{i,j}$, and let
$\rho=\mu_1*\cdots*\mu_m$ be the real-line convolution of their
representatives on $[0,1)$.
The quotient map $\pi:\R\to\T=\R/\Z$ sends $x$ to $x+\Z$, represented by
$x-\lfloor x\rfloor$ in $[0,1)$. For a Borel set $E\subset[0,1)$ identified with its image in $\T$,
$(\pi_\#\rho)(E)=\rho(\pi^{-1}(E))=\sum_{r=0}^{m-1}\rho(E+r)$
since $\rho$ is carried by $[0,m)$. This circle measure satisfies
\begin{equation}\label{app:convolution-identity}
 \pi_\#\rho=\nu_{2^{1-m}b}.
\end{equation}
Indeed, periodicity and convolution give
$\widehat{\pi_\#\rho}(k)=\widehat\rho(k)=\prod_{i=1}^{m}\widehat{\mu_i}(k)$
for $k\in\Z$. If $k$ has a signed representation $\varepsilon$, it is unique by
\eqref{eq:sep}, so this product is $\prod_{\varepsilon_j\ne0}(2^{-m}b_j)$.
At every unrepresented integer both Fourier coefficients vanish.

The next theorem characterizes multilinear extension on positive-mass
subsets of the factors. Its converse transfers Tanko's convolution
argument on the circle \cite[Lemma~4.3.4]{Tanko} to the real-line measure $\rho$.

\begin{theorem}\label{app:multilinear-theorem}
Let $m\ge1$ and $2<s<\infty$. Suppose the Riesz products
$\mu_1,\ldots,\mu_m$ have common frequencies satisfying \eqref{eq:sep},
that is, $\lambda_j>2\sum_{k<j}\lambda_k$ for $j\ge2$.
Then the following are equivalent.
\begin{enumerate}
\item $b\in\ell^s$.
\item $\mathcal C_s(\rho)<\infty$.
\item There is a constant $C<\infty$ such that
\begin{equation}\label{app:multilinear-bound}
 \left\|\prod_{i=1}^m\widehat{g_i\mu_i}\right\|_{L^s(\R)}
 \le C\prod_{i=1}^m\|g_i\|_{L^2(\mu_i)}
 \qquad(g_i\in L^2(\mu_i)).
\end{equation}
\item Some nonzero finite positive measure \(\nu\ll\rho\) satisfies
      \(\widehat\nu\in L^s(\R)\).
\end{enumerate}
More generally, $\widehat{F\rho}\in L^s(\R)$ for a nonzero
$F\in L^1(\rho)$ implies $b\in\ell^s$. For any choice of nonzero
$h_i\in L^2(\mu_i)$,
\begin{equation}\label{app:fixed-tuple}
 \prod_i\widehat{h_i\mu_i}\in L^s(\R)
 \quad\Longleftrightarrow\quad b\in\ell^s .
\end{equation}
The forward implication in \eqref{app:fixed-tuple} holds whenever each
$h_i$ is a nonzero member of $L^1(\mu_i)$.

For Borel sets $B_i$ with $\mu_i(B_i)>0$, the multilinear estimate
\eqref{app:multilinear-bound} for the restrictions $\mu_i|_{B_i}$ holds
exactly when $b\in\ell^s$. The same criterion characterizes linear
extension for their convolution and for $\rho|_B$ on any Borel set $B$
with $\rho(B)>0$.
\end{theorem}

\begin{proof}
If $b\in\ell^s$, then $2^{1-m}b\in\ell^s$, so
\eqref{app:convolution-identity} and Proposition~\ref{prop:quant}
give $\mathcal D_s(\pi_\#\rho)<\infty$.
For a trigonometric polynomial $P$,
$\int_\R|P|^2\,d\rho=\int_\T|P|^2\,d(\pi_\#\rho)$.
Duality thus gives $\mathcal D_s(\rho)=\mathcal D_s(\pi_\#\rho)$,
and modulation \eqref{eq:mod} proves (2).
For $g_i\in L^2(\mu_i)$ the weighted convolution
$(g_1\mu_1)*\cdots*(g_m\mu_m)$ equals $H\rho$, where $H$ is
the conditional expectation of $\prod_i g_i(x_i)$ given
$\sum_i x_i$ under the product probability. Thus
$\|H\|_{L^2(\rho)}\le\prod_i\|g_i\|_{L^2(\mu_i)}$.
Taking Fourier transforms proves (3). Choosing all \(g_i=1\) gives
\(\widehat\rho\in L^s(\R)\), so \(\nu=\rho\) satisfies (4).

\smallskip\noindent\emph{A claim on the circle.}\enspace
If $d\notin\ell^s$, then every nonzero $h\in L^1(\nu_d)$ satisfies
$(\widehat{h\nu_d}(k))_{k\in\Z}\notin\ell^s$.
Put $q=2s/(s-2)$. Since $|d_j|\le1$,
one can choose disjoint finite blocks $I_l$ satisfying
$1\le\sum_{j\in I_l}|d_j|^s\le2$. Set
$c_j=l^{-1/2}|d_j|^{(s-2)/2}$ on $I_l$, and zero elsewhere.
Then $0\le c_j\le1$, $\sum_jc_j^q\le2\sum_l l^{-q/2}<\infty$,
and $\sum_j|d_jc_j|^2\ge\sum_l l^{-1}=\infty$.
For $\eta=\nu_c$, formula \eqref{eq:moment} gives
$\widehat\eta\in\ell^q(\Z)$. The circle convolution
$\nu_d*_{\T}\eta=\nu_{dc/2}$, with amplitudes $d_jc_j/2$, is singular by Proposition~\ref{prop:end}.
Write $\gamma_k=\widehat{h\nu_d}(k)$. If $(\gamma_k)_k$ belonged to $\ell^s$, then for each
$l\in\Z$ the sequence $(\gamma_{k+l}\widehat\eta(k))_k$ would belong to
$\ell^2$ by H\"older, since $1/s+1/q=1/2$. Hence
$\tau_l=(\e^{-2\pi ilx}h\nu_d)*_{\T}\eta$ would have an $L^2$ density.
Also $|\tau_l|\le(|h|\nu_d)*_{\T}\eta\ll\nu_d*_{\T}\eta$.
The absolute continuity follows by pushing forward
$(|h|\nu_d)\otimes\eta\ll\nu_d\otimes\eta$ under addition.
Thus $\tau_l$ would be singular and hence zero. Now
$\gamma_l=\widehat{\tau_l}(0)=0$ for every $l$, contradicting
Fourier uniqueness.

\smallskip\noindent\emph{The converse and localization.}\enspace
Take \(0\ne F\in L^1(\rho)\) with
\(\widehat{F\rho}\in L^s(\R)\). This includes (4) with \(F=d\nu/d\rho\).
By Fourier uniqueness choose \(t\in\R\) with \(\widehat{F\rho}(t)\ne0\).
The pushforward \(\tau=\pi_\#(\e^{-2\pi itx}F\rho)\) has a density in
\(L^1(\pi_\#\rho)\), and \(\widehat\tau(0)=\widehat{F\rho}(t)\ne0\).
Applying \eqref{eq:sample} on the compact support of \(\rho\) to the weight
\(\e^{-2\pi itx}F\) gives
\((\widehat\tau(k))_k=(\widehat{F\rho}(k+t))_k\in\ell^s\).
Since \(\pi_\#\rho=\nu_{2^{1-m}b}\) by \eqref{app:convolution-identity},
the claim applied to this nonzero density with \(d=2^{1-m}b\) gives \(2^{1-m}b\in\ell^s\), hence \(b\in\ell^s\).

For nonzero $h_i\in L^1(\mu_i)$ the weighted convolution is
absolutely continuous with respect to $\rho$. It is nonzero because
its Fourier transform is a product of entire functions (by compact support),
none identically zero (by Fourier uniqueness).
Applying the preceding implication to its density proves the \(L^1\)
obstruction and, with (3), \eqref{app:fixed-tuple}.
Restriction to positive-mass Borel sets in each factor preserves (3)
by extension by zero. Both the convolution of the restricted factors
and a restriction of $\rho$ to a positive-mass Borel set are nonzero
positive measures dominated by $\rho$. For either measure $\rho_0$,
write $w=d\rho_0/d\rho$. Since $0\le w\le1$, every $G\in L^2(\rho_0)$
satisfies $\|Gw\|_{L^2(\rho)}\le\|G\|_{L^2(\rho_0)}$, and (2)
therefore transfers to $\rho_0$. Conversely, testing any of the restricted estimates on
constants supplies a nonzero measure as in (4).
\end{proof}

We now use \eqref{app:convolution-identity} to determine the regularity of $\rho$.

\begin{proposition}\label{app:regularity}
Assume the common frequencies of $\mu_1,\ldots,\mu_m$ satisfy \eqref{eq:sep}.
If $b\notin\ell^2$, then $\rho$ is singular. If
$b\in\ell^2\setminus\ell^1$, its density is essentially unbounded
and belongs to $L^r(\R)$ for every $1\le r<\infty$. If $b\in\ell^1$,
its density is bounded. For $\rho=\mu^{*n}$, the two sequence
conditions become $a\in\ell^{2n}$ and $a\in\ell^n$, respectively.
\end{proposition}

\begin{proof}
Apply Proposition~\ref{prop:end} to the circle product in
\eqref{app:convolution-identity}. Its amplitudes are a fixed
nonzero multiple of $b$, so the thresholds are $b\in\ell^2$ and
$b\in\ell^1$.
Since $\rho$ is carried by $[0,m)$, its restrictions to $[k,k+1)$,
$k=0,\ldots,m-1$, project to positive measures with sum $\pi_\#\rho$.
If $\pi_\#\rho=W\,dx$, these projected measures have densities $w_k\le W$
with $\sum_k w_k=W$ almost everywhere. Translating the slices back to $\R$
shows that the density of $\rho$ lies in $L^r(\R)$ exactly when $W\in L^r(\T)$,
including $r=\infty$. In the singular case, the preimage of a Lebesgue-null
set carrying $\pi_\#\rho$ is Lebesgue-null and carries $\rho$.
\end{proof}

\medskip\noindent\textbf{Complementary amplitudes.}\enspace
We prescribe the lower endpoint of the bilinear extension range and whether
it is attained, even though neither factor admits linear extension at any
finite exponent.
Fix $s_0>2$ and $\gamma\ge0$. Take $\lambda_j=4^j+1$, so that
$\lambda_{j+1}>3\lambda_j$ and \eqref{eq:sep} holds. Put
$u_j=(j+1)^{-1/s_0}(\log(j+2))^{-\gamma}$. Give the two factors
amplitudes $(1,u_j)$ at even indices and $(u_j,1)$ at odd indices.
Thus the large amplitudes occur at complementary indices, while
their products satisfy $a_{1,j}a_{2,j}=u_j$ for every $j$.
Neither individual product has a finite linear extension exponent,
since its Fourier coefficients have modulus $1/2$ at infinitely many
$\lambda_j$. Their convolution is singular by Proposition~\ref{app:regularity},
as $u\notin\ell^2$. The bilinear estimate holds for $s>s_0$ and at
$s=s_0$ exactly when $\gamma>1/s_0$. It fails for $2<s<s_0$ by
Theorem~\ref{app:multilinear-theorem}, and for $0<s\le2$ by
Plancherel and boundedness of the transform of the singular convolution.
On positive-mass pieces the bilinear range follows from
Theorem~\ref{app:multilinear-theorem} for $s>2$ and from singularity of
the restricted convolution for $0<s\le2$. Each individual piece still
fails every finite linear extension estimate, by the case $m=1$ of that
theorem for $s>2$ and by singularity for $0<s\le2$. Oliveira and de Orellana
\cite[Proposition~3.4 and Examples~3.9--3.10]{OdO} obtain multilinear
estimates from convolution densities and also give examples with singular
convolution. Here both individual estimates fail and the bilinear
endpoint can be prescribed.

\subsection{Weighted convolutions and an attained endpoint}
\label{app:convolutions}
For $s=2n$, the linear criterion and Plancherel give an $L^2$ bound
for weighted convolutions and a lower bound for the Lebesgue measure of
sumsets under \eqref{eq:super}.

\begin{corollary}\label{app:weighted-convolution}
Assume only \eqref{eq:super}, and let $n\ge2$ be
an integer. The following conditions are equivalent.
\[
 a\in\ell^{2n},\qquad \mu^{*n}\in L^2(\R),\qquad
 \|(g\mu)^{*n}\|_2\le C\|g\|_{L^2(\mu)}^n
   \quad(g\in L^2(\mu),\ C \text{ independent of }g).
\]
When they hold, one has
\begin{equation}\label{app:mixed-weighted-convolution}
 \|(g_1\mu)*\cdots*(g_n\mu)\|_2
 \le\mathcal C_{2n}(\mu)^n\prod_i\|g_i\|_{L^2(\mu)} .
\end{equation}
For Borel sets $B_1,\ldots,B_n\subset[0,1)$,
\begin{equation}\label{app:sumset-bound}
 |B_1+\cdots+B_n|
 \ge\mathcal C_{2n}(\mu)^{-2n}\prod_i\mu(B_i).
\end{equation}
\end{corollary}

\begin{proof}
Plancherel and uniqueness of the Fourier transform give
$\|(g\mu)^{*n}\|_2=\|\widehat{g\mu}\|_{2n}^n$, where the left side
is taken to be infinite when the measure has no $L^2$ density.
The equivalences follow from Theorem~\ref{thm:main}. H\"older and Plancherel give
\eqref{app:mixed-weighted-convolution}. The convolution of the
restrictions $\mu|_{B_i}$ has mass $M=\prod_i\mu(B_i)$ and is
carried by $B_1+\cdots+B_n$, an analytic and hence Lebesgue-measurable
set. Its squared $L^2$ norm is at most $\mathcal C_{2n}(\mu)^{2n}M$.
Cauchy--Schwarz gives \eqref{app:sumset-bound} when $M>0$, and the
bound is immediate when $M=0$.
\end{proof}

\medskip\noindent\textbf{An attained even exponent.}\enspace
We construct a Riesz product for which extension holds at the sharp endpoint
$s=2n$ even though its $n$-fold convolution has an essentially unbounded density.
Fix $n\ge2$ and take
\begin{equation}\label{app:chen-endpoint-example}
 \lambda_j=4^j+1,\qquad
 a_j=(j+1)^{-1/(2n)}(\log(j+2))^{-1/n}.
\end{equation}
The frequencies satisfy \eqref{eq:sep} as above. The integral
test gives $a\in\ell^{2n}$ and $a\notin\ell^s$ for $0<s<2n$.
Theorem~\ref{thm:main} gives extension at $2n$ and above.
Proposition~\ref{app:regularity} gives singularity of $\mu^{*k}$
for $1\le k<n$, and an essentially unbounded density belonging to
all finite $L^r$ spaces, $r\ge1$, at $k=n$. In particular $\mu$ itself is singular,
which excludes $0<s\le2$ by testing on $1$. Thus the full finite
extension range is $[2n,\infty)$.

For $1<r\le\infty$, Chen's convolution-power theorem
\cite[Theorem~1]{Chen} gives $L^2$ extension at $s\ge2kr'$
when $\mu^{*k}\in L^r$, with $r'=1$ for $r=\infty$.
At $k=n$ it supplies every $s>2n$ in \eqref{app:chen-endpoint-example}.
Its endpoint hypothesis would require a bounded density. Smaller
convolution powers are singular, and larger orders require $s\ge2k>2n$.
The criterion of Theorem~\ref{thm:main} therefore reaches an endpoint
that no direct application of Chen's theorem at any order gives.

\subsection*{Declaration of competing interest}
The author declares no competing financial interests or personal
relationships that could have influenced this work.

\subsection*{Data availability}
No datasets were generated or analysed in this theoretical study.

\subsection*{Declaration of generative AI use}
The author used OpenAI's ChatGPT/Codex to edit the English throughout
the manuscript. These tools also helped revise the introduction,
the presentation of the translated-grid argument in Lemma~\ref{lem:rec},
the converse at the quadratic endpoint in Proposition~\ref{prop:end},
and the formulation of Theorem~\ref{app:multilinear-theorem}.
They assisted with preliminary checks of the proofs, examples
and references. The author takes full responsibility for the mathematical
arguments, references and final text.

\begingroup
\linespread{0.94}

\endgroup

\end{document}